\documentclass[11pt,a4paper]{article}
\usepackage[T1]{fontenc}
\usepackage[utf8]{inputenc}
\usepackage{amsmath,amssymb,amsthm,mathtools}
\usepackage{authblk,booktabs,enumitem,float}
\usepackage{tikz,pgfplots}
\pgfplotsset{compat=1.18}
\usepackage{geometry}
\usepackage{hyperref}
\hypersetup{colorlinks=true,linkcolor=blue,citecolor=blue,urlcolor=blue}

\newtheorem{theorem}{Theorem}[section]
\newtheorem{proposition}[theorem]{Proposition}
\newtheorem{lemma}[theorem]{Lemma}
\newtheorem{corollary}[theorem]{Corollary}
\theoremstyle{definition}

\theoremstyle{remark}
\newtheorem{remark}[theorem]{Remark}

\numberwithin{equation}{section}
\allowdisplaybreaks[2]
\setlist[enumerate]{itemsep=2pt,topsep=4pt}

\renewcommand{\d}{\mathrm{d}}
\newcommand{\N}{\mathbb N}
\newcommand{\R}{\mathbb R}
\newcommand{\C}{\mathbb C}
\newcommand{\Li}{\operatorname{Li}_2}
\newcommand{\Lip}{\operatorname{Lip}}
\newcommand{\dimH}{\dim_{\mathrm H}}
\newcommand{\cL}{\mathcal L}
\newcommand{\cR}{\mathcal R}
\newcommand{\cB}{\mathcal B}

\title{Hausdorff dimension of sets with bounded or large digits in $r$-generalized continued fractions}

\author[1]{Alexandru Ionel Toma}
\affil[1]{Faculty of Applied Sciences, National University of Science and Technology POLITEHNICA Bucharest, Splaiul Independentei 313, 060042 Bucharest, Romania\\
e-mail: \href{mailto:toma.alexandru87@yahoo.com}{toma.alexandru87@yahoo.com}}

\author[1,2]{Gabriela Ileana Sebe\thanks{Corresponding author}}
\affil[2]{Gheorghe Mihoc-Caius Iacob Institute of Mathematical Statistics and Applied Mathematics of the Romanian Academy, Calea 13 Sept. 13, 050711 Bucharest, Romania\\ e-mail: \href{mailto:igsebe@yahoo.com}{igsebe@yahoo.com}}

\date{}

\begin{document}
\maketitle

\begin{abstract}
The $r$-generalized continued fraction expansions, $r>0$, form a one-parameter family of continued fraction algorithms that contains the regular continued fraction expansion as the case $r=1$. We study the Hausdorff dimension of the sets $E_r(M)$ and $F_r(\alpha)$ of numbers in $(0,1)$ whose digits are bounded above by $M$ and bounded below by $\alpha$, respectively. We prove explicit lower and upper bounds for $\dim_{\mathrm H}E_r(M)$, valid for all $r>0$ and $M\ge1$, which for $r=1$ improve Jarn\'ik's classical estimates. As consequences, the set of numbers with bounded digits has full Hausdorff dimension, $\dim_{\mathrm H}E_r(M)\sim\log(M+1)/\log(1/r)$ as $r\to0$, and the transition between the regimes of small $r$ and large $M$ takes place when $Mr$ is of order one. For fixed $r$ we establish the Hensley-type asymptotic expansion $\dim_{\mathrm H}E_r(M)=1-c_r/M-2c_r^2\log M/M^2+O(M^{-2})$ as $M\to\infty$, where $1/c_r$ is the product of $\log(1+r)$ and the entropy of the associated Gauss-type map. The constant $c_r$ is given in closed form in terms of the dilogarithm and decreases strictly from $+\infty$ to $3/\pi^2$ as $r$ increases. For large digits we show that $\dim_{\mathrm H}F_r(\alpha)$ is, up to $O(\alpha^{-2}/\log\alpha)$, the root of an explicit equation involving the Hurwitz zeta function. This yields explicit bounds, which for $r=1$ recover and slightly improve Good's classical estimates, and the asymptotic formula $2\log\alpha\,\big(\dim_{\mathrm H}F_r(\alpha)-\frac{1}{2}\big)=\log\log\alpha-\log\log\log\alpha-\frac{1}{2}\log r+o(1)$ as $\alpha\to\infty$. The set of numbers whose digits tend to infinity has Hausdorff dimension $1/2$ for every $r>0$. Numerical computations illustrate the results.
\end{abstract}

\medskip
\noindent\textbf{MSC (2020):} Primary 11K55, 28A80; Secondary 11K50, 37C30.

\medskip
\noindent\textbf{Keywords:} $r$-generalized continued fractions; Hausdorff dimension; bounded digits; large digits; Jarn\'ik's theorem; Hensley's theorem; Good's theorem; transfer operator.

\section{Introduction}\label{sec:intro}

\subsection{The expansion}
For $r>0$, the $r$-generalized continued fraction ($r$-GCF) expansion was introduced in \cite{Sanchez}. It is generated by the map $T_r:[0,1]\to[0,1]$,
\begin{equation}\label{eq:Tr}
T_r(x)=\frac{1-x}{rx}-\Big\lfloor\frac{1-x}{rx}\Big\rfloor\quad(0<x\le1),\qquad T_r(0)=0,
\end{equation}
and every $x$ in the set $\Omega_r$ of points whose orbit never hits $0$ has the expansion
\[
x=\cfrac{1}{1+a_1r+\cfrac{r}{1+a_2r+\cfrac{r}{1+a_3r+\ddots}}},\qquad
a_1(x)=\Big\lfloor\frac{1-x}{rx}\Big\rfloor,\quad a_{n+1}(x)=a_1(T_r^nx),
\]
with digits $a_n\in\N_0=\{0,1,2,\ldots\}$. The complement $[0,1]\setminus\Omega_r$ is countable. For $r=1$ one recovers the regular continued fraction (RCF) expansion, the RCF partial quotients being $a_n+1$. The map $T_r$ preserves the probability measure
\[
\d G_r(x)=\frac{r}{\log(1+r)}\,\frac{\d x}{1+rx},
\]
and the metrical theory of the expansion was developed in \cite{TS1,TS2,T}: the digit process is a random system with complete connections, it satisfies Gauss--Kuzmin-type theorems with an exponential rate of convergence, it is exponentially $\psi$-mixing, and the sums of its digits obey the theorems of Khinchin, Diamond--Vaaler and Philipp. In the present paper we study the fractal geometry of some exceptional sets defined by restrictions on the digits. This question was raised in \cite[Section~9]{T}.

For $\vartheta$-expansions, Jarn\'ik-type bounds were obtained in \cite{SLS-PM}; for $N$-expansions, Jarn\'ik-type and Good-type results were proved in \cite{CSL}. Exceptional sets defined by the growth of the largest digit were studied for $\vartheta$-expansions in \cite{SLS-JGA,SLS-PM}. The $r$-GCF expansion differs from these in two respects. First, the digit $0$ is admissible and the branch corresponding to it is not a contraction when $r>1$: its derivative at $0$ equals $-r$. Second, the parameter varies in the continuum $(0,\infty)$, and we want estimates whose dependence on $r$ is explicit.

\subsection{Notation}
For $M\in\N_0$ and $\alpha\in\N_0$ let
\begin{align*}
E_r(M)&=\{x\in\Omega_r:\ a_n(x)\le M\ \text{for all }n\ge1\},\\
F_r(\alpha)&=\{x\in\Omega_r:\ a_n(x)\ge \alpha\ \text{for all }n\ge1\},
\end{align*}
and
\[
\mathrm{Bad}_r=\bigcup_{M\ge0}E_r(M),\qquad F_r=\{x\in\Omega_r:\ a_n(x)\to\infty\}.
\]
Note that $E_r(0)$ consists of one point, the fixed point of the branch with digit $0$. We write $\dimH$ for the Hausdorff dimension \cite{Falconer}.

\subsection{Main results}
Put
\begin{align}
s_-(r,M)&=1-\frac{\log\Big(1+\dfrac{1+r}{(M+1)r}\Big)}{\log\big(1+\frac1r\big)},\label{eq:sminus}\\
s_+(r,M)&=1-\frac{\log\Big(1+\dfrac{1}{(M+1)r}\Big)}{\log\dfrac{(1+Mr)(1+(M+2)r)}{r}}.\label{eq:splus}
\end{align}

\begin{theorem}[Jarn\'ik-type bounds]\label{thm:jarnik}
For every $r>0$ and every integer $M\ge1$,
\[
\max\{0,s_-(r,M)\}\ \le\ \dimH E_r(M)\ \le\ s_+(r,M)<1.
\]
\end{theorem}

For $r=1$ the set $E_1(M)$ is the set of irrationals whose RCF partial quotients are at most $K=M+1$, and Theorem~\ref{thm:jarnik} gives
\[
1-\frac{\log(1+2/K)}{\log2}\ \le\ \dimH E_1(M)\ \le\ 1-\frac{\log(1+1/K)}{\log\big(K(K+2)\big)} ,
\]
that is,
\[
1-\frac{2+o(1)}{K\log2}\le\dimH E_1(M)\le1-\frac{1+o(1)}{2K\log K}\qquad(K\to\infty).
\]
Jarn\'ik's bounds \cite{Jarnik} are $1-\frac{4}{K\log 2}\le\dimH E_1(M)\le1-\frac1{8K\log K}$ for $K>8$. Since $\log(1+2/K)\le2/K$, $\log(1+1/K)\ge1/(K+1)$ and $\log(K(K+2))\le2\log(K+1)$, our bounds improve Jarn\'ik's in the whole range $K>8$ of his theorem; in fact, the corresponding inequalities between the expressions hold for every $K\ge2$.

\begin{corollary}\label{cor:jarnik}
\begin{enumerate}[label=\upshape(\alph*)]
\item For every $r>0$ we have $\lim_{M\to\infty}\dimH E_r(M)=1$; in particular, $\dimH\mathrm{Bad}_r=1$.
\item For every integer $M\ge1$,
\[
\lim_{r\to0}\ \dimH E_r(M)\cdot\log\frac1r=\log(M+1).
\]
\item If $r\to0$ and $M=M(r)\ge1$ varies so that $\log(1+Mr)=o(\log(1/r))$, then
\[
1-\dimH E_r(M)\sim\frac{\log\big(1+\frac1{(M+1)r}\big)}{\log(1/r)} .
\]
In particular, if $(M+1)r\to x\in(0,\infty)$, then $\big(1-\dimH E_r(M)\big)\log\frac1r\to\log\big(1+\frac1x\big)$.
\end{enumerate}
\end{corollary}

Part (b) has a simple interpretation: as $r\to0$, the $M+1$ inverse branches $u_0,\ldots,u_M$ of $T_r$ (Section~\ref{sec:prelim}) that generate $E_r(M)$ become similarities with ratio close to $r$. Part (c) describes the transition between the regime of (b) and that of Theorem~\ref{thm:hensley} below, and shows that it takes place when $Mr$ is of order one. If $(M+1)r\to0$, the right-hand side of (c) is asymptotic to $\log\big(1/((M+1)r)\big)/\log(1/r)$, in accordance with (b); if $(M+1)r\to\infty$, it is asymptotic to $1/\big((M+1)r\log(1/r)\big)$, which by Proposition~\ref{prop:cr} is asymptotic to the leading term $c_r/M$ of Theorem~\ref{thm:hensley}.

The next result is the analogue of Hensley's theorem \cite{Hensley} for regular continued fractions. Let
\begin{equation}\label{eq:hr}
h_r=\int_0^1\log|T_r'|\,\d G_r=-\log r-\frac{2\Li(-r)}{\log(1+r)}
\end{equation}
be the entropy of $T_r$ with respect to $G_r$ \cite[Chapter~6]{Sanchez}, \cite[Theorem~8.1]{T}, where $\Li(z)=\sum_{k\ge1}z^k/k^2$ is the dilogarithm, continued analytically to $\C\setminus(1,\infty)$. Put
\begin{equation}\label{eq:cr}
c_r=\frac{1}{h_r\log(1+r)}=\frac{1}{-2\Li(-r)-\log r\,\log(1+r)}.
\end{equation}

\begin{theorem}[Hensley-type expansion]\label{thm:hensley}
For every $r>0$, as $M\to\infty$,
\[
\dimH E_r(M)=1-\frac{c_r}{M}-\frac{2c_r^2\log M}{M^2}+O\Big(\frac1{M^2}\Big).
\]
\end{theorem}

For $r=1$ we have $c_1=6/\pi^2$, and Theorem~\ref{thm:hensley} is Hensley's formula $\dimH E_1(M)=1-\frac{6}{\pi^2K}-\frac{72\log K}{\pi^4K^2}+O(K^{-2})$, $K=M+1$. The leading term has the meaning observed for other systems \cite{Hensley,KL09,FP12}: since
\[
G_r(a_1>M)=\frac{1}{\log(1+r)}\log\Big(1+\frac{r}{1+(M+1)r}\Big)=\frac{1}{M\log(1+r)}+O\Big(\frac1{M^2}\Big),
\]
we have $1-\dimH E_r(M)\sim G_r(a_1>M)/h_r$, the measure of the removed hole divided by the Lyapunov exponent. Das, Fishman, Simmons and Urba\'nski \cite{DFSU23} developed a general perturbation theory for conformal iterated function systems from which generators with small derivative are added or removed; it yields asymptotic expansions of this type and, in particular, strengthens Hensley's formula for regular continued fractions. Our proof of Theorem~\ref{thm:hensley} is direct and gives the coefficients explicitly for every $r>0$; note that for $r>1$ the branch $u_0$ is not a contraction, so that the system $\{u_k\}$ is not itself a conformal iterated function system in the usual sense.

\begin{proposition}\label{prop:cr}
The function $r\mapsto c_r$ is strictly decreasing on $(0,\infty)$, $c_1=6/\pi^2$, and
\[
c_r\sim\frac{1}{r\,(2+\log(1/r))}\quad(r\to0),\qquad \lim_{r\to\infty}c_r=\frac{3}{\pi^2}.
\]
\end{proposition}

Finally, we consider large digits. For real $x\ge1$ let $\Theta_r(x)$ be the unique number $s>\frac12$ such that
\begin{equation}\label{eq:Theta}
\sum_{j=0}^\infty\Big(\frac{r}{(1+(x+j)r)^2}\Big)^{s}=1 ,
\end{equation}
that is, $r^{-s}\zeta(2s,x+1/r)=1$, where $\zeta(\cdot,\cdot)$ is the Hurwitz zeta function. For an integer $x=\alpha$ the terms of \eqref{eq:Theta} are the numbers $|u_k'(0)|^s$, $k\ge\alpha$, where $u_k$ are the inverse branches of $T_r$ (Section~\ref{sec:prelim}). For $x>1/\sqrt r$ let $\tau_r(x)$ be the unique $\tau>0$ such that $\tau\,r^{(1+\tau)/2}x^{\tau}=1$; explicitly,
\[
\tau_r(x)=\frac{W(\lambda/\sqrt r)}{\lambda},\qquad \lambda=\log(x\sqrt r),
\]
where $W$ is the Lambert $W$ function, the inverse of $v\mapsto ve^v$ on $[0,\infty)$ \cite{Corless}. The existence and uniqueness of $\Theta_r(x)$ and $\tau_r(x)$ are verified in Section~\ref{sec:good}.

\begin{theorem}[Good-type theorem]\label{thm:good}
Let $r>0$.
\begin{enumerate}[label=\upshape(\alph*)]
\item For every integer $\alpha\ge1$,
\[
\Theta_r\Big(\alpha+\frac1{1+\alpha r}\Big)\le\dimH F_r(\alpha)\le\Theta_r(\alpha),
\]
and, with $\eta_\alpha=r/(1+\alpha r)^2$,
\[
0<\Theta_r(\alpha)-\Theta_r\Big(\alpha+\frac1{1+\alpha r}\Big)\le\frac{3\eta_\alpha}{\log(1/\eta_\alpha)} .
\]
In particular, $\dimH F_r(\alpha)=\Theta_r(\alpha)+O(\alpha^{-2}/\log\alpha)$ as $\alpha\to\infty$.
\item For every integer $\alpha\ge2$,
\[
\frac12+\frac12\,\tau_r\Big(\alpha+1+\frac1r\Big)<\dimH F_r(\alpha)<\frac12+\frac12\,\tau_r\Big(\alpha-1+\frac1r\Big)<1 .
\]
\item As $\alpha\to\infty$,
\[
\dimH F_r(\alpha)=\frac12+\frac{W(L/\sqrt r)}{2L}+O\Big(\frac{\log\log\alpha}{\alpha\log^2\alpha}\Big),\qquad L=\log(\alpha\sqrt r);
\]
in particular,
\[
\dimH F_r(\alpha)=\frac12+\frac{\log\log\alpha-\log\log\log\alpha-\frac12\log r+o(1)}{2\log\alpha}.
\]
\item $\dimH F_r(\alpha)>\frac12$ for every $\alpha\in\N_0$, and $\dimH F_r=\frac12$.
\end{enumerate}
\end{theorem}

Part (a) says that, up to an error $O(\alpha^{-2}/\log\alpha)$, the dimension of $F_r(\alpha)$ is the root of the equation $\sum_{k\ge\alpha}|u_k'(0)|^s=1$, in which the derivatives of all inverse branches are evaluated at the single point $0$. The interval in (a) is already very narrow for moderate $\alpha$ (Table~\ref{tab:good}). In the second formula of (c), the parameter $r$ enters only through the term $-\frac12\log r$: the first two terms of the asymptotic expansion of $\dimH F_r(\alpha)-\frac12$ do not depend on $r$. Part (b) gives bounds in closed form, from which we derive estimates of the form found by Good.

\begin{corollary}\label{cor:good}
Let $r>0$ and let $\alpha\ge2$ be an integer. Put $A=\alpha-1+\frac1r$ and $B=\alpha+1+\frac1r$.
\begin{enumerate}[label=\upshape(\alph*)]
\item If $\log\log A\ge\max\{1,\frac1r\}$, then $\dimH F_r(\alpha)<\dfrac12+\dfrac{\log\log A}{2\log A}$.
\item If $\log B\ge e\max\{1,r\}$, then $\dimH F_r(\alpha)>\dfrac12+\dfrac{1}{2\log B}$.
\end{enumerate}
\end{corollary}

For $r=1$ the set $F_1(\alpha)$ consists of the irrationals whose RCF partial quotients are at least $K=\alpha+1$, and Corollary~\ref{cor:good} gives
\[
\frac12+\frac{1}{2\log(K+1)}<\dimH F_1(\alpha)<\frac12+\frac{\log\log(K-1)}{2\log(K-1)},
\]
the lower bound for $K\ge15$ and the upper bound for $K\ge17$. Up to the replacement of $\log(K+2)$ by $\log(K+1)$ in the lower bound, these are Good's estimates \cite{Good}, which he proved for $K\ge20$. For $r=1$, Das, Fishman, Simmons and Urba\'nski \cite[Theorem~1.2]{DFSU23} obtained a complete asymptotic expansion of $\dimH F_1(\alpha)$ as $\alpha\to\infty$; its first terms are those of part (c). Part (d) is the analogue of Good's theorem \cite{Good} that the set of irrationals whose partial quotients tend to infinity has Hausdorff dimension $1/2$; results of this type for $d$-decaying Gauss-like systems were obtained by Jordan and Rams \cite{JR}. Our proofs are elementary and use the same lemmas as the proof of Theorem~\ref{thm:jarnik}.

\subsection{Method and organization}
The proofs of Theorems~\ref{thm:jarnik} and~\ref{thm:good} rest on exact formulas for two ratios (Lemma~\ref{lem:ratio}): the ratio of the lengths of a cylinder and of its parent, and the corresponding ratio of the derivatives at $0$ of the inverse branches. The first ratio telescopes when summed over the digits, which gives Theorem~\ref{thm:jarnik}; the second depends only weakly on the parent cylinder when the digits are large, which gives Theorem~\ref{thm:good}. These formulas are combined with a covering lemma and a mass distribution lemma (Section~\ref{sec:principles}). For Theorem~\ref{thm:hensley} we use the transfer operators of the system on the space of Lipschitz functions, the spectral gap of the Perron--Frobenius operator proved in \cite{TS1,T}, and an analytic perturbation argument.

Section~\ref{sec:prelim} collects the properties of cylinders. Section~\ref{sec:principles} contains the covering and the mass distribution lemmas. Theorem~\ref{thm:jarnik} and Corollary~\ref{cor:jarnik} are proved in Section~\ref{sec:jarnik}, Theorem~\ref{thm:hensley} and Proposition~\ref{prop:cr} in Section~\ref{sec:hensley}, and Theorem~\ref{thm:good} and Corollary~\ref{cor:good} in Section~\ref{sec:good}. Section~\ref{sec:num} contains numerical values and Section~\ref{sec:concl} some open problems.

\section{Cylinders and inverse branches}\label{sec:prelim}

Throughout, $r>0$ is fixed. A \emph{word} is a finite sequence $w=(k_1,\ldots,k_n)\in\N_0^n$, $n\ge0$; we write $|w|=n$, and $wk$, $uv$ for concatenations. The empty word is denoted by $\varnothing$.

\subsection{Inverse branches}
For $k\in\N_0$ let
\[
u_k(t)=\frac{1}{1+kr+rt},\qquad t\in[0,1],
\]
and for a word $w=(k_1,\ldots,k_n)$ let $\chi_w=u_{k_1}\circ\cdots\circ u_{k_n}$, $\chi_\varnothing=\mathrm{id}$. Each $u_k$ is a decreasing M\"obius map of $[0,1]$ into $(0,1]$ with
\[
|u_k'(t)|=\frac{r}{(1+kr+rt)^2},\qquad u_k([0,1])=\Big[\frac{1}{1+(k+1)r},\frac1{1+kr}\Big].
\]
If $0\le t<1$ and $x=u_k(t)$, then $(1-x)/(rx)=k+t$, so that $a_1(x)=k$ and $T_rx=t$. Conversely, every $x\in(0,1]$ satisfies $x=u_{a_1(x)}(T_rx)$.

The numerators and denominators attached to $w$ are defined, as in \cite{TS1,T}, by $p_0=0$, $q_0=1$, $p_1=1$, $q_1=1+k_1r$ and
\[
p_j=(1+k_jr)p_{j-1}+rp_{j-2},\qquad q_j=(1+k_jr)q_{j-1}+rq_{j-2},\qquad 2\le j\le n ;
\]
equivalently, the recursion holds for $1\le j\le n$ with $p_{-1}=1/r$ and $q_{-1}=0$. For $w=(a_1(x),\ldots,a_n(x))$ these are the convergents $p_{r,n}/q_{r,n}$ of \cite{TS1,T}. The following facts are proved in \cite[Section~2]{TS1} and \cite[Section~2]{T}:
\begin{equation}\label{eq:chi}
\chi_w(t)=\frac{p_n+rt\,p_{n-1}}{q_n+rt\,q_{n-1}},\qquad
|\chi_w'(t)|=\frac{r^n}{(q_n+rt\,q_{n-1})^2},\qquad t\in[0,1],
\end{equation}
\begin{equation}\label{eq:qgrowth}
q_{n-1}\le q_n,\qquad q_n\ge(1+r)^{\lfloor n/2\rfloor}.
\end{equation}

\subsection{Cylinders}
For a word $w=(k_1,\ldots,k_n)$ let
\[
C(w)=\{x\in(0,1]:\ T_r^{i-1}x\ne0\ \text{and}\ a_i(x)=k_i\ \text{for }1\le i\le n\},\qquad I(w)=C(w)\cap\Omega_r .
\]

\begin{lemma}\label{lem:cyl}
For every word $w$,
\[
\chi_w((0,1))\subset C(w)\subset\chi_w([0,1]).
\]
Consequently $C(w)$ is an interval with endpoints $\chi_w(0)$ and $\chi_w(1)$, the set $C(w)\setminus I(w)$ is countable, and cylinders $C(w)$, $C(w')$ with $|w|=|w'|$ and $w\ne w'$ are disjoint. The length $|I(w)|:=|\chi_w(1)-\chi_w(0)|$ equals
\begin{equation}\label{eq:length}
|I(w)|=\int_0^1|\chi_w'(t)|\,\d t=\frac{r^n}{q_n(q_n+r\,q_{n-1})}.
\end{equation}
\end{lemma}

\begin{proof}
The case $w=\varnothing$ is trivial. Let $n\ge1$ and write $w=(k_1,w')$. If $t\in\chi_{w'}((0,1))$, then $t\in(0,1)$, because each $u_k$ maps $(0,1)$ into $(0,1)$, and $t\in C(w')$ by induction. The point $x=u_{k_1}(t)$ satisfies $a_1(x)=k_1$ and $T_rx=t\ne0$, so $x\in C(w)$. Conversely, if $x\in C(w)$, then $x=u_{k_1}(T_rx)$ with $T_rx\in[0,1)$; for $n=1$ this gives $x\in u_{k_1}([0,1])$, and for $n\ge2$ we have $T_rx\in C(w')\subset\chi_{w'}([0,1])$ by induction, so $x\in\chi_w([0,1])$.

The set $C(w)\setminus I(w)$ is contained in $\bigcup_{j\ge0}T_r^{-j}\{0\}$, which is countable because every point has countably many preimages. Two cylinders of the same order with different words are disjoint, since a point cannot have two different $i$-th digits. Formula \eqref{eq:length} follows from \eqref{eq:chi} and the identity $p_nq_{n-1}-p_{n-1}q_n=(-r)^{n-1}$ \cite{TS1}.
\end{proof}

\begin{lemma}\label{lem:basic}
For every word $w$ of length $n$:
\begin{enumerate}[label=\upshape(\alph*)]
\item $\sup_{[0,1]}|\chi_w'|\le(1+r)^2\inf_{[0,1]}|\chi_w'|$, and $(1+r)^{-2}|\chi_w'(t)|\le|I(w)|\le(1+r)^2|\chi_w'(t)|$ for every $t\in[0,1]$;
\item $|I(w)|\le r^n/q_n^2\le(1+r)\big(\tfrac{r}{1+r}\big)^n$.
\end{enumerate}
\end{lemma}

\begin{proof}
(a) By \eqref{eq:chi}, the ratio between the largest and the smallest value of $|\chi_w'|$ is $\big((q_n+rq_{n-1})/q_n\big)^2\le(1+r)^2$, by \eqref{eq:qgrowth}. Since $|I(w)|$ is the mean value of $|\chi_w'|$ over $[0,1]$, it lies between these extreme values, and so does $|\chi_w'(t)|$.
(b) The first inequality is \eqref{eq:length}. For the second, use \eqref{eq:qgrowth} and $2\lfloor n/2\rfloor\ge n-1$.
\end{proof}

\subsection{The ratio of a cylinder to its parent}
For a word $w$ of length $n$ let
\[
\sigma(w)=r\,\frac{q_{n-1}}{q_n}\in[0,r],\quad \sigma(\varnothing)=0,\qquad\ell(w)=|\chi_w'(0)|=\frac{r^n}{q_n^2}.
\]
By \eqref{eq:length}, $\ell(w)=(1+\sigma(w))\,|I(w)|$; hence
\begin{equation}\label{eq:ellI}
|I(w)|\le\ell(w)\le(1+r)\,|I(w)|,\qquad \ell(\varnothing)=|I(\varnothing)|=1 .
\end{equation}

\begin{lemma}\label{lem:ratio}
For every word $w$ and every $k\in\N_0$, with $\sigma=\sigma(w)$,
\begin{equation}\label{eq:ratio}
\frac{|I(wk)|}{|I(w)|}=\rho_k(\sigma):=\frac{r(1+\sigma)}{(1+kr+\sigma)(1+(k+1)r+\sigma)},\qquad
\frac{\ell(wk)}{\ell(w)}=\frac{r}{(1+kr+\sigma)^2}.
\end{equation}
Consequently, for every $\sigma\in[0,r]$,
\begin{enumerate}[label=\upshape(\roman*)]
\item $\dfrac{r}{(1+kr)(1+(k+2)r)}\le\rho_k(\sigma)\le\dfrac{r(1+r)}{(1+kr)(1+(k+1)r)}$, and $\rho_k(\sigma)$ is decreasing in $k$;
\item $\displaystyle\sum_{k=0}^{M}\rho_k(\sigma)=\frac{(M+1)r}{1+(M+1)r+\sigma}$ for $M\in\N_0$, and $\displaystyle\sum_{k\ge\alpha}\rho_k(\sigma)=\frac{1+\sigma}{1+\alpha r+\sigma}$ for $\alpha\in\N_0$.
\end{enumerate}
\end{lemma}

\begin{proof}
Let $q_j$ be the denominators of $w$ and $q_j'$ those of $wk$. Then $q'_{n+1}=(1+kr)q_n+rq_{n-1}=(1+kr+\sigma)q_n$ and $q'_{n+1}+rq'_n=(1+(k+1)r+\sigma)q_n$, while $q_n+rq_{n-1}=(1+\sigma)q_n$. Formulas \eqref{eq:ratio} follow from \eqref{eq:length} and the definition of $\ell$.

(i) The monotonicity in $k$ is clear. The upper bound follows from $1+\sigma\le1+r$ and $\sigma\ge0$ in the denominator. For the lower bound note that $1+kr+\sigma\le(1+\sigma)(1+kr)$ and $1+(k+1)r+\sigma\le1+(k+2)r$.

(ii) We have $\rho_k(\sigma)=(1+\sigma)\big(\frac{1}{1+kr+\sigma}-\frac1{1+(k+1)r+\sigma}\big)$, and both sums telescope.
\end{proof}

\subsection{Points with prescribed digits}

\begin{lemma}\label{lem:coding}
For every sequence $(k_i)_{i\ge1}\in\N_0^{\N}$ there is exactly one $x\in\Omega_r$ with $a_i(x)=k_i$ for all $i$. The map $\pi:\N_0^{\N}\to\Omega_r$ so defined is a bijection, and it is continuous for the product topology.
\end{lemma}

\begin{proof}
Let $w_n=(k_1,\ldots,k_n)$. The compact intervals $\chi_{w_n}([0,1])$ are nested, and their lengths tend to $0$ by Lemma~\ref{lem:basic}(b), so they intersect in one point $x$. For $a,b\in\N_0$ we have $u_b([0,1])\subset(0,1]$ and $u_a((0,1])\subset(0,1)$, hence $u_a(u_b([0,1]))\subset(0,1)$. Therefore $x\in\chi_{w_{n+2}}([0,1])\subset\chi_{w_n}((0,1))\subset C(w_n)$ for all $n$, by Lemma~\ref{lem:cyl}. Thus all digits of $x$ are defined, $x\in\Omega_r$, and $a_i(x)=k_i$. Uniqueness and continuity follow from $|I(w_n)|\to0$.
\end{proof}

\begin{lemma}\label{lem:position}
Let $D\in\N_0$ and let $z\in\Omega_r$ satisfy $a_1(z)\le D$ and $a_2(z)\le D$. Then
\[
\kappa_D\le z\le1-\kappa_D,\qquad \kappa_D:=\frac{\min\{1,r\}}{1+(D+2)r}.
\]
\end{lemma}

\begin{proof}
Since $z=u_{a_1(z)}(T_rz)$ with $T_rz\in[0,1)$, we get $z>u_{a_1(z)}(1)=\frac1{1+(a_1(z)+1)r}\ge\frac1{1+(D+1)r}$. In the same way $T_rz\ge y_0:=\frac1{1+(D+1)r}$, so $z\le\frac1{1+ry_0}$ and $1-z\ge\frac{ry_0}{1+ry_0}=\frac{r}{1+(D+2)r}$.
\end{proof}

\begin{corollary}[Separation]\label{cor:gap}
Let $v$ be a word of length $n$, let $k\ne k'$, and let $x\in I(vk)$, $y\in I(vk')$. If $a_{n+2}(x)\le D$ and $a_{n+3}(x)\le D$, then
\[
|x-y|\ge\kappa_D(1+r)^{-2}\,|I(vk)| .
\]
\end{corollary}

\begin{proof}
We have $x=\chi_{vk}(z)$ with $z=T_r^{n+1}x\in[\kappa_D,1-\kappa_D]$ by Lemma~\ref{lem:position}. The point $y$ lies in $C(vk')$, which is disjoint from $C(vk)\supset\chi_{vk}((0,1))$. Since $\chi_{vk}$ is monotone, the distance from $x$ to the complement of $\chi_{vk}((0,1))$ is at least $\min\{|\chi_{vk}(z)-\chi_{vk}(0)|,|\chi_{vk}(z)-\chi_{vk}(1)|\}\ge\kappa_D\inf|\chi_{vk}'|$, and Lemma~\ref{lem:basic}(a) gives the claim.
\end{proof}

\section{A covering lemma and a mass distribution lemma}\label{sec:principles}

For a set $D\subset\N_0$ let $E_D=\{x\in\Omega_r: a_n(x)\in D\ \text{for all }n\}$. More generally, for a sequence $\mathbf D=(D_n)_{n\ge1}$ of nonempty sets let $E_{\mathbf D}=\{x\in\Omega_r: a_n(x)\in D_n\ \text{for all }n\}$, and call a word $w=(k_1,\ldots,k_n)$ \emph{$\mathbf D$-admissible} if $k_i\in D_i$ for $i\le n$.

In both lemmas below, $\Lambda$ denotes one of the two functions $w\mapsto|I(w)|$ and $w\mapsto\ell(w)$ on words. By \eqref{eq:ellI}, in both cases $\Lambda(\varnothing)=1$ and
\begin{equation}\label{eq:lambdaI}
|I(w)|\le\Lambda(w)\le(1+r)\,|I(w)|\qquad\text{for every word }w.
\end{equation}

\begin{lemma}[Covering]\label{lem:covering}
Let $\varnothing\ne D\subset\N_0$ (finite or infinite) and $s\in(0,1]$. If
\begin{equation}\label{eq:cov}
\sum_{k\in D}\Lambda(wk)^s\le\Lambda(w)^s\qquad\text{for every word }w\text{ with letters in }D,
\end{equation}
then $\mathcal H^s(E_D)\le1$, and hence $\dimH E_D\le s$.
\end{lemma}

\begin{proof}
For every $n$, the sets $I(w)$, $w\in D^n$, cover $E_D$, and their diameters are at most $(1+r)(r/(1+r))^n$ by Lemma~\ref{lem:basic}(b). Summing \eqref{eq:cov} over $w\in D^{n-1}$ and iterating, we get from \eqref{eq:lambdaI} that $\sum_{w\in D^n}|I(w)|^s\le\sum_{w\in D^n}\Lambda(w)^s\le\Lambda(\varnothing)^s=1$. Hence $\mathcal H^s_\delta(E_D)\le1$ for every $\delta>0$.
\end{proof}

\begin{lemma}[Mass distribution]\label{lem:mdp}
Let $\mathbf D=(D_n)_{n\ge1}$ be a sequence of finite nonempty subsets of $\N_0$, let $B_n=\max D_n$, and assume that
\begin{equation}\label{eq:Bn}
\log(1+B_n)=o(n)\qquad(n\to\infty).
\end{equation}
Let $s\in(0,1]$. If
\begin{equation}\label{eq:mdpcond}
\sum_{k\in D_{n+1}}\Lambda(wk)^s\ge\Lambda(w)^s\qquad\text{for every $n\ge0$ and every $\mathbf D$-admissible $w$ of length $n$,}
\end{equation}
then $\dimH E_{\mathbf D}\ge s$.
\end{lemma}

\begin{proof}
\emph{The measure.} Let $\Sigma=\prod_{n\ge1}D_n$ with the product topology. For an admissible word $w$ of length $n$ and $k\in D_{n+1}$ put
\[
p(w,k)=\frac{\Lambda(wk)^s}{\sum_{j\in D_{n+1}}\Lambda(wj)^s}.
\]
By Kolmogorov's extension theorem there is a Borel probability measure $\nu$ on $\Sigma$ such that the cylinder $[wk]$ has measure $\nu([w])\,p(w,k)$. By Lemma~\ref{lem:coding}, the coding map $\pi$ restricted to $\Sigma$ is continuous and injective, and $\pi(\Sigma)=E_{\mathbf D}$. Let $\mu=\nu\circ\pi^{-1}$. Then $\mu(E_{\mathbf D})=1$ and $\mu(I(w))=\nu([w])$ for every admissible $w$. By \eqref{eq:mdpcond}, induction on $|w|$ and \eqref{eq:lambdaI},
\begin{equation}\label{eq:muI}
\mu(I(w))\le\Lambda(w)^s\le(1+r)^s|I(w)|^s\qquad\text{for every admissible }w.
\end{equation}
In particular $\mu$ has no atoms.

\emph{Constants.} For $n\ge0$ put $D_n^*=\max\{B_{n+2},B_{n+3}\}$ and
\[
c_n=\kappa_{D_n^*}(1+r)^{-2}\,\frac{r}{(1+B_{n+1}r)(1+(B_{n+1}+2)r)} .
\]
By \eqref{eq:Bn}, $\log(1/c_n)=o(n)$. Let $\varepsilon>0$. Since every word of length $n$ satisfies $\log(1/|I(w)|)\ge n\log(1+1/r)-\log(1+r)$ (Lemma~\ref{lem:basic}(b)), there is $n_\varepsilon$ such that
\[
c_n\ge|I(w)|^\varepsilon\qquad\text{for all $n\ge n_\varepsilon$ and all words $w$ of length $n$.}
\]
Let $c_*=\min\{1,c_0,\ldots,c_{n_\varepsilon-1}\}>0$.

\emph{H\"older estimate.} Let $U\subset\R$ with $|U|\le1$. If $U\cap E_{\mathbf D}$ has at most one point, then $\mu(U)=0$. Otherwise let $w$ be the longest word that is a prefix of the digit sequences of all points of $U\cap E_{\mathbf D}$; it is admissible, of some length $n$, and $U\cap E_{\mathbf D}\subset I(w)$. There are $x,y\in U\cap E_{\mathbf D}$ with $a_{n+1}(x)=k\ne k'=a_{n+1}(y)$. Since $a_{n+2}(x)\le B_{n+2}$ and $a_{n+3}(x)\le B_{n+3}$, Corollary~\ref{cor:gap} and Lemma~\ref{lem:ratio}(i) (with $k\le B_{n+1}$) give
\[
|U|\ge|x-y|\ge\kappa_{D_n^*}(1+r)^{-2}|I(wk)|\ge c_n|I(w)| .
\]
By \eqref{eq:muI}, $\mu(U)=\mu(U\cap E_{\mathbf D})\le\mu(I(w))\le(1+r)^s|I(w)|^s$. If $n\ge n_\varepsilon$, then $|U|\ge|I(w)|^{1+\varepsilon}$, so $\mu(U)\le(1+r)^s|U|^{s/(1+\varepsilon)}$. If $n<n_\varepsilon$, then $|I(w)|\le|U|/c_*$ and $\mu(U)\le(1+r)^sc_*^{-s}|U|^s\le(1+r)^sc_*^{-s}|U|^{s/(1+\varepsilon)}$. By the mass distribution principle \cite[Principle~4.2]{Falconer}, $\dimH E_{\mathbf D}\ge s/(1+\varepsilon)$, and $\varepsilon$ is arbitrary.
\end{proof}

\section{Proof of Theorem~\ref{thm:jarnik} and Corollary~\ref{cor:jarnik}}\label{sec:jarnik}

Fix $r>0$ and $M\ge1$. For a word $w$ with letters in $\{0,\ldots,M\}$ write $\sigma=\sigma(w)\in[0,r]$ and $\rho_k=\rho_k(\sigma)$. By Lemma~\ref{lem:ratio}, for every $s\in(0,1]$,
\begin{equation}\label{eq:sumratio}
\sum_{k=0}^M|I(wk)|^s=|I(w)|^s\sum_{k=0}^M\rho_k\,\rho_k^{s-1},\qquad \sum_{k=0}^M\rho_k=\frac{(M+1)r}{1+(M+1)r+\sigma}.
\end{equation}

\emph{Lower bound.} We may assume $s:=s_-(r,M)>0$; note that $s<1$. Since $\rho_k$ decreases in $k$, $\rho_k\le\rho_0=\frac{r}{1+r+\sigma}\le\frac r{1+r}$, and $s-1<0$, we get $\rho_k^{s-1}\ge\big(\frac{1+r}{r}\big)^{1-s}$. With $\sigma\le r$, \eqref{eq:sumratio} gives
\[
\sum_{k=0}^M|I(wk)|^s\ge|I(w)|^s\Big(1+\frac1r\Big)^{1-s}\frac{(M+1)r}{1+(M+2)r}.
\]
By the definition \eqref{eq:sminus} of $s$, $(1+\frac1r)^{1-s}=1+\frac{1+r}{(M+1)r}=\frac{1+(M+2)r}{(M+1)r}$, so the right-hand side equals $|I(w)|^s$. Lemma~\ref{lem:mdp} with $\Lambda(w)=|I(w)|$ and $D_n=\{0,\ldots,M\}$ gives $\dimH E_r(M)\ge s$.

\emph{Upper bound.} Let $s=s_+(r,M)$. We first check that $0<s<1$. Put $K=\frac{(1+Mr)(1+(M+2)r)}{r}$. Since $(1+Mr)(1+(M+2)r)\ge1+(M+1)r$, we have $K\big/\big(1+\frac1{(M+1)r}\big)\ge M+1\ge2$, so $0<\log(1+\frac1{(M+1)r})<\log K$ and $s\in(0,1)$. By Lemma~\ref{lem:ratio}(i), $\rho_k\ge\rho_M\ge K^{-1}$ for $0\le k\le M$, hence $\rho_k^{s-1}\le K^{1-s}$, and \eqref{eq:sumratio} with $\sigma\ge0$ gives
\[
\sum_{k=0}^M|I(wk)|^s\le|I(w)|^s\,K^{1-s}\frac{(M+1)r}{1+(M+1)r}=|I(w)|^s ,
\]
because $K^{1-s}=1+\frac1{(M+1)r}$ by \eqref{eq:splus}. Lemma~\ref{lem:covering} with $\Lambda(w)=|I(w)|$ gives $\dimH E_r(M)\le s$. \qed

\begin{proof}[Proof of Corollary~\ref{cor:jarnik}]
(a) For fixed $r$, $s_-(r,M)\to1$ as $M\to\infty$, and $E_r(M)\subset\mathrm{Bad}_r$.

(b) Let $L=\log(1/r)\to\infty$. Then
\begin{gather*}
1-s_-(r,M)=\frac{\log(1+(M+2)r)-\log(M+1)+L}{\log(1+r)+L},\\
1-s_+(r,M)=\frac{\log(1+(M+1)r)-\log(M+1)+L}{\log\big((1+Mr)(1+(M+2)r)\big)+L}.
\end{gather*}
In both cases $1-s_\pm(r,M)=1-\frac{\log(M+1)+O(r)}{L+O(r)}$, so $L\,s_\pm(r,M)\to\log(M+1)$, and Theorem~\ref{thm:jarnik} gives the claim.

(c) Let $r<1$, $L=\log(1/r)$, $y=(M+1)r$ and $g=\log(1+1/y)$. Since $t\mapsto\log(1+t)$ is concave and vanishes at $0$, we have $\log(1+(1+r)/y)\le(1+r)g$; together with $\log(1+1/r)\ge L$ this gives $1-s_-(r,M)\le(1+r)g/L$. Since $Mr\le y$ and $(M+2)r\le2y$, we have $(1+Mr)(1+(M+2)r)\le(1+2y)^2$, hence $1-s_+(r,M)\ge g/(L+2\log(1+2y))$. By Theorem~\ref{thm:jarnik},
\[
\frac{1}{1+2\log(1+2y)/L}\le\frac{\big(1-\dimH E_r(M)\big)L}{g}\le1+r .
\]
Since $y\le2Mr$, the hypothesis gives $\log(1+2y)\le\log4+\log(1+Mr)=o(L)$, and the claim follows.
\end{proof}

\begin{remark}\label{rem:jarnik}
The lower bound $s_-(r,M)$ of Theorem~\ref{thm:jarnik} is positive if and only if $r<M$, because $(1+r)/((M+1)r)<1/r$ exactly when $r<M$; for instance, it vanishes for $r=M=1$ (Table~\ref{tab:bounds}). The reason is that the branch $u_0$ expands near $0$ when $r>1$, so that the crude bound $\rho_k\le r/(1+r)$ is far from the typical contraction. For fixed $r$, $1-s_-(r,M)$ is of order $1/M$ and $1-s_+(r,M)$ is of order $1/(M\log M)$ as $M\to\infty$; by Theorem~\ref{thm:hensley}, $1-\dimH E_r(M)$ is of order $1/M$, so the lower bound has the correct order of magnitude.
\end{remark}

\section{The Hensley-type expansion}\label{sec:hensley}

\subsection{Transfer operators}
Let $\cB$ be the Banach space of complex-valued Lipschitz functions on $[0,1]$ with the norm $\|f\|=\|f\|_\infty+\Lip(f)$. We use $\|g f\|\le\|g\|\,\|f\|$. Put
\[
g_k(t)=|u_k'(t)|=\frac{r}{(1+kr+rt)^2},\qquad g_k^s=\exp(s\log g_k),\quad s\in\C .
\]
For $\operatorname{Re}s>\frac12$ and $M\in\N_0\cup\{\infty\}$ define
\[
\cL_{s,M}f(t)=\sum_{k=0}^{M}g_k(t)^s f(u_k(t)),\qquad \cL_s=\cL_{s,\infty},\qquad \cR_{s,M}=\cL_s-\cL_{s,M}.
\]
By the chain rule, for real $s$, $n\ge1$ and finite $M$,
\begin{equation}\label{eq:iterate}
\cL_{s,M}^nf(t)=\sum_{w\in\{0,\ldots,M\}^n}|\chi_w'(t)|^s f(\chi_w(t)).
\end{equation}

\begin{lemma}\label{lem:Lbounded}
Let $\Delta=\{s\in\C:\ \frac34\le\operatorname{Re}s\le\frac54,\ |\operatorname{Im}s|\le1\}$. There is a constant $C$ such that, for $s\in\Delta$ and $k\in\N_0$,
\[
\|g_k^s\,(f\circ u_k)\|\le C(1+kr)^{-2\operatorname{Re}s}\|f\| .
\]
Consequently $s\mapsto\cL_s$ and $s\mapsto\cL_{s,M}$ are analytic on the interior of $\Delta$ with values in the bounded operators on $\cB$, and
\[
\|\cR_{s,M}\|\le C'\,M^{1-2\operatorname{Re}s},\qquad s\in\Delta,\ M\ge1 .
\]
\end{lemma}

\begin{proof}
Let $\sigma=\operatorname{Re}s$. We have $|g_k^s|=g_k^\sigma\le r^\sigma(1+kr)^{-2\sigma}$ and $|\frac{\d}{\d t}g_k^s|=|s|\,g_k^\sigma\,\frac{2r}{1+kr+rt}\le 2r|s|\,g_k^\sigma$, so $\|g_k^s\|\le(1+2r|s|)r^\sigma(1+kr)^{-2\sigma}$. Moreover $\|f\circ u_k\|\le(1+r)\|f\|$, since $|u_k'|\le r$. This proves the first estimate. The series defining $\cL_s$ and $\cR_{s,M}$ therefore converge in operator norm, uniformly on $\Delta$, and each term is analytic in $s$; finally $\sum_{k>M}(1+kr)^{-2\sigma}\le r^{-2\sigma}\sum_{k>M}k^{-2\sigma}\le r^{-2\sigma}M^{1-2\sigma}/(2\sigma-1)$.
\end{proof}

\subsection{The unperturbed operator}
Let $h(t)=\frac{r}{\log(1+r)}\frac1{1+rt}$ be the density of $G_r$. The operator $\cL_1$ is the Perron--Frobenius operator of $T_r$ with respect to Lebesgue measure: $\int_0^1(\cL_1f)\varphi\,\d t=\int_0^1f\,(\varphi\circ T_r)\,\d t$ for $f\in L^1$, $\varphi\in L^\infty$ \cite[Section~4]{TS1}. The Perron--Frobenius operator with respect to $G_r$ is $U_rf=h^{-1}\cL_1(hf)$ \cite[Section~4]{TS1}, and by \cite[Theorem~2.1 and Lemma~7.4]{T} there are $C>0$ and $\theta\in(0,1)$ with
\[
\Big\|U_r^nf-\int_0^1f\,\d G_r\Big\|\le C\theta^n\|f\|,\qquad f\in\cB,\ n\ge1 .
\]
Since multiplication by $h$ and multiplication by $1/h$ are bounded operators on $\cB$, it follows that
\begin{equation}\label{eq:gapL1}
\cL_1^n f=\Big(\int_0^1f\,\d t\Big)h+\mathcal N^nf,\qquad \|\mathcal N^n\|\le C\theta^n ,
\end{equation}
where $\mathcal N=\cL_1-\Pi_1$, $\Pi_1f=(\int_0^1f\,\d t)\,h$. Thus $1$ is a simple isolated eigenvalue of $\cL_1$ on $\cB$, with eigenvector $h$ and eigenfunctional $\nu_1(f)=\int_0^1f\,\d t$, and the rest of the spectrum lies in $\{|z|\le\theta\}$.

\subsection{Perturbation}
We use the following standard consequences of the resolvent calculus \cite[Chapter~IV, \S3]{Kato}.

\begin{lemma}\label{lem:pert}
Let $\eta=\frac{1-\theta}{4}$. There are $\varepsilon_0>0$ and $C_0$ such that every bounded operator $A$ on $\cB$ with $\|A-\cL_1\|\le\varepsilon_0$ has the following properties.
\begin{enumerate}[label=\upshape(\roman*)]
\item The spectrum of $A$ meets the disc $\{|z-1|<\eta\}$ in exactly one point $\lambda_A$, which is a simple eigenvalue; the corresponding spectral projection has the form $\Pi_Af=\nu_A(f)h_A$ with $Ah_A=\lambda_Ah_A$, $\nu_A\circ A=\lambda_A\nu_A$, $\nu_A(h_A)=1$, and the rest of the spectrum lies in $\{|z|\le\theta+\eta\}$.
\item $|\lambda_A-1|+\|\Pi_A-\Pi_1\|+\|h_A-h\|+\|\nu_A-\nu_1\|\le C_0\|A-\cL_1\|$.
\item If $A'$ is another such operator, then $\|\Pi_{A'}-\Pi_A\|\le C_0\|A'-A\|$, and
\[
\big|\lambda_{A'}-\lambda_A+\nu_A\big((A-A')h_A\big)\big|\le C_0\|A'-A\|^2 .
\]
\item $\|A^n(I-\Pi_A)\|\le C_0(\theta+2\eta)^n$ for $n\ge1$.
\item If $A=A(s)$ depends analytically on a complex parameter, so do $\lambda_A$, $\Pi_A$, $h_A$ and $\nu_A$. If $A$ maps real functions to real functions, then $\lambda_A$ is real and $\Pi_A$, $h_A$, $\nu_A$ are real.
\end{enumerate}
\end{lemma}

\begin{proof}
Let $\Gamma_1=\{|z-1|=\eta\}$ and $\Gamma_2=\{|z|=\theta+2\eta\}$. The resolvent $(z-\cL_1)^{-1}$ is bounded on the closed set $\{|z-1|\ge\eta,\ |z|\ge\theta+\eta\}$, by \eqref{eq:gapL1}, and uniformly bounded there (it tends to $0$ at infinity). By a Neumann series, the same holds for $A$, with twice the bound, if $\|A-\cL_1\|$ is small. Then $\Pi_A=\frac1{2\pi i}\oint_{\Gamma_1}(z-A)^{-1}\d z$ is a projection with $\|\Pi_A-\Pi_1\|\le C\|A-\cL_1\|$; for $\|\Pi_A-\Pi_1\|<1$ it has rank one. Put $h_A=\Pi_Ah/\nu_1(\Pi_Ah)$ and define $\nu_A$ by $\Pi_Af=\nu_A(f)h_A$. This gives (i) and (ii), and (iv) follows from $A^n(I-\Pi_A)=\frac1{2\pi i}\oint_{\Gamma_2}z^n(z-A)^{-1}\d z$. The first estimate in (iii) follows in the same way from the second resolvent identity. For the second, let $h'=\Pi_{A'}h_A$, so that $A'h'=\lambda_{A'}h'$. Applying $\nu_A$ and using $\nu_A\circ A=\lambda_A\nu_A$,
\[
\lambda_{A'}\nu_A(h')=\nu_A(A'h')=\lambda_A\nu_A(h')-\nu_A\big((A-A')h'\big).
\]
Since $\|h'-h_A\|=\|(\Pi_{A'}-\Pi_A)h_A\|\le C\|A'-A\|$, we have $\nu_A(h')=1+O(\|A'-A\|)$ and $\nu_A((A-A')h')=\nu_A((A-A')h_A)+O(\|A'-A\|^2)$; dividing by $\nu_A(h')$ gives (iii). For (v), the resolvent is analytic in the parameter; if $A$ is real, then complex conjugation maps $\Pi_A$ to the spectral projection for the conjugate disc, which is the same disc.
\end{proof}

By Lemma~\ref{lem:Lbounded} there is $\delta\in(0,\frac14]$ with $\|\cL_s-\cL_1\|\le\varepsilon_0/2$ for $|s-1|\le\delta$, and there is $M_0$ with $\|\cR_{s,M}\|\le\varepsilon_0/2$ for $|s-1|\le\delta$ and $M\ge M_0$. For such $s$ and $M$ we write $\lambda(s),h_s,\nu_s$ for the quantities of Lemma~\ref{lem:pert} with $A=\cL_s$, and $\lambda_M(s)$ for $\lambda_A$ with $A=\cL_{s,M}$. Note that $h_1=h$, $\nu_1(f)=\int_0^1f\,\d t$ and $\lambda(1)=1$.

\begin{lemma}\label{lem:lambda}
\begin{enumerate}[label=\upshape(\alph*)]
\item $\lambda$ is analytic on $\{|s-1|<\delta\}$, real on the real axis, and $\lambda'(1)=-h_r$.
\item For real $s\in[1-\delta,1]$ and $M\ge M_0$,
\[
\big|\lambda_M(s)-\lambda(s)+\nu_s(\cR_{s,M}h_s)\big|\le C_0\|\cR_{s,M}\|^2 .
\]
\end{enumerate}
\end{lemma}

\begin{proof}
(b) is Lemma~\ref{lem:pert}(iii) with $A=\cL_s$ and $A'=\cL_{s,M}$. For (a), analyticity and reality follow from Lemma~\ref{lem:pert}(v). Applying Lemma~\ref{lem:pert}(iii) with $A=\cL_1$ and $A'=\cL_s$ and using $\|\cL_s-\cL_1-(s-1)\cL_1'\|=O(|s-1|^2)$, where $\cL_1'f=\sum_k(\log g_k)\,g_k\,f\circ u_k$, we get $\lambda(s)=1+(s-1)\nu_1(\cL_1'h)+O(|s-1|^2)$. On the cylinder $I(k)$ we have $u_k(T_rx)=x$ and $g_k(T_rx)=|T_r'(x)|^{-1}$, so the change of variables $x=u_k(t)$ gives
\[
\nu_1(\cL_1'h)=\sum_{k\ge0}\int_0^1\log g_k(t)\,g_k(t)\,h(u_kt)\,\d t=\sum_{k\ge0}\int_{I(k)}\log\frac1{|T_r'(x)|}\,h(x)\,\d x=-h_r .
\]
The integral defining $h_r$ converges because $|T_r'(x)|=1/(rx^2)$. Its value \eqref{eq:hr} follows from $\int_0^1\log x\,\d G_r(x)=\Li(-r)/\log(1+r)$ \cite[Remark~8.3]{T}.
\end{proof}

\begin{lemma}\label{lem:pressure}
Shrinking $\delta$ and enlarging $M_0$ if necessary, the following holds for every real $s\in[1-\delta,1]$ and every integer $M\ge M_0$: $\lambda_M(s)>0$, and
\[
P_M(s):=\lim_{n\to\infty}\frac1n\log\sum_{w\in\{0,\ldots,M\}^n}|I(w)|^s=\log\lambda_M(s).
\]
\end{lemma}

\begin{proof}
Let $\varphi=\Pi_{s,M}h$, where $\Pi_{s,M}$ is the spectral projection of $\cL_{s,M}$; it is real-valued and $\cL_{s,M}\varphi=\lambda_M(s)\varphi$. By Lemma~\ref{lem:pert}(ii), $\|\varphi-h\|\le\|\Pi_{s,M}-\Pi_1\|\,\|h\|\le C_0\|h\|(\|\cL_s-\cL_1\|+\|\cR_{s,M}\|)$, which is at most $\frac12\min h$ after shrinking $\delta$ and enlarging $M_0$. Then $\frac12\min h\le\varphi\le2\max h$. By \eqref{eq:iterate} and Lemma~\ref{lem:basic}(a),
\[
\lambda_M(s)^n\varphi(t)=\sum_{|w|=n}|\chi_w'(t)|^s\varphi(\chi_w(t))
\]
lies between $(1+r)^{-2s}\frac{\min h}{2}Z_n$ and $(1+r)^{2s}\,2\max h\,Z_n$, where $Z_n=\sum_{|w|=n}|I(w)|^s$. Hence $\lambda_M(s)>0$ and $\frac1n\log Z_n\to\log\lambda_M(s)$.
\end{proof}

\begin{lemma}[Bowen's formula]\label{lem:bowen}
For every $M\ge1$ the limit $P_M(s)$ exists for every real $s$, $P_M$ is continuous and strictly decreasing, and $\dimH E_r(M)$ is its unique zero.
\end{lemma}

\begin{proof}
By Lemma~\ref{lem:basic}(b) we can fix $n_0$ with $(1+r)^3(r/(1+r))^{n_0}<1$; then every $\chi_w$ with $|w|=n_0$ is a contraction of $[0,1]$, since $\sup|\chi_w'|\le(1+r)^2|I(w)|$. The maps $\chi_w$, $w\in\{0,\ldots,M\}^{n_0}$, form a finite iterated function system of real-analytic contractions; the open intervals $\chi_w((0,1))$ are pairwise disjoint by Lemma~\ref{lem:cyl}, and all compositions have bounded distortion by Lemma~\ref{lem:basic}(a). For such systems the limit set has Hausdorff dimension equal to the zero of the pressure defined with the lengths of the cylinders, and the pressure is continuous and strictly decreasing \cite[Theorem~3.15]{MU96}, \cite[Chapter~5]{Falconer97}. The pressure of the iterated system is $n_0P_M$. Finally, the limit set is $\bigcap_n\bigcup_{|w|=n}\chi_w([0,1])$, which differs from $E_r(M)$ by a countable set (Lemma~\ref{lem:cyl}).
\end{proof}

\subsection{Proof of Theorem~\ref{thm:hensley}}
Let $s_M=\dimH E_r(M)$ and $\varepsilon=1-s_M$. By Theorem~\ref{thm:jarnik},
\[
0<\varepsilon\le1-s_-(r,M)\le\frac{1+r}{(M+1)r\log(1+\frac1r)}=:\frac{C_1}{M+1},
\]
so $s_M\in[1-\delta,1]$ for $M\ge M_1$, with $M_1\ge M_0$. By Lemmas~\ref{lem:pressure} and~\ref{lem:bowen}, $\lambda_M(s_M)=1$ for $M\ge M_1$. In what follows, $O(\cdot)$ is uniform in $M\ge M_1$.

\emph{Step 1: size of the remainder.} For $s\in[1-\delta,1]$, Lemma~\ref{lem:Lbounded} gives $\|\cR_{s,M}\|\le C'M^{1-2s}$. At $s=s_M$ this is $C'M^{-1}M^{2\varepsilon}=O(M^{-1})$, because $\varepsilon\log M=O(\log M/M)$.

\emph{Step 2: the equation for $\varepsilon$.} By Lemma~\ref{lem:lambda}(b) and Step 1,
\[
1=\lambda_M(s_M)=\lambda(s_M)-\nu_{s_M}(\cR_{s_M,M}h_{s_M})+O(M^{-2}).
\]
By Lemma~\ref{lem:lambda}(a), $\lambda(s_M)=1+h_r\varepsilon+O(\varepsilon^2)=1+h_r\varepsilon+O(M^{-2})$. By Lemma~\ref{lem:pert}(ii),(v) applied along the analytic family $\cL_s$, $\|h_s-h\|+\|\nu_s-\nu_1\|=O(|s-1|)$, hence
\[
\nu_{s_M}(\cR_{s_M,M}h_{s_M})=\nu_1(\cR_{s_M,M}h)+O(\varepsilon\|\cR_{s_M,M}\|)=\Phi_M(s_M)+O(M^{-2}),
\]
where
\[
\Phi_M(s):=\nu_1(\cR_{s,M}h)=\int_0^1\sum_{k>M}g_k(t)^s\,h(u_k(t))\,\d t .
\]
Therefore
\begin{equation}\label{eq:eqeps}
h_r\,\varepsilon=\Phi_M(s_M)+O(M^{-2}).
\end{equation}

\emph{Step 3: asymptotics of $\Phi_M$.} Write $g_k(t)^s=r^{-s}(k+a_t)^{-2s}$ with $a_t=(1+rt)/r\in[\frac1r,\frac1r+1]$, and
\[
h(u_k(t))=\frac{r}{\log(1+r)}\cdot\frac{1+kr+rt}{1+(k+1)r+rt}=\frac{r}{\log(1+r)}\big(1+e_k(t)\big),\qquad |e_k(t)|\le\frac{1}{k+1}.
\]
For $a\in[\frac1r,\frac1r+1]$ and $s\in[\frac34,1]$, comparison with integrals of the decreasing function $x\mapsto(x+a)^{-2s}$ gives
\[
\sum_{k>M}(k+a)^{-2s}=\frac{M^{1-2s}}{2s-1}+O(M^{-2s}),\qquad \sum_{k>M}\frac{(k+a)^{-2s}}{k+1}=O(M^{-2s}),
\]
uniformly in $a$ and $s$. Hence
\[
\Phi_M(s)=\frac{r^{1-s}}{\log(1+r)}\Big(\frac{M^{1-2s}}{2s-1}+O(M^{-2s})\Big).
\]
At $s=s_M=1-\varepsilon$ we have $r^{\varepsilon}=1+O(\varepsilon)$, $\frac1{1-2\varepsilon}=1+O(\varepsilon)$, $M^{-2s_M}=O(M^{-2})$ and, since $\varepsilon\log M\to0$,
\[
M^{1-2s_M}=M^{-1}e^{2\varepsilon\log M}=M^{-1}\big(1+2\varepsilon\log M+O(\varepsilon^2\log^2M)\big).
\]
Using $\varepsilon=O(1/M)$ we obtain
\begin{equation}\label{eq:Phi}
\Phi_M(s_M)=\frac{1+2\varepsilon\log M}{M\log(1+r)}+O(M^{-2}).
\end{equation}

\emph{Step 4: conclusion.} By \eqref{eq:eqeps}, \eqref{eq:Phi} and $c_r=1/(h_r\log(1+r))$,
\[
\varepsilon=\frac{c_r}{M}\big(1+2\varepsilon\log M\big)+O(M^{-2}).
\]
This first gives $\varepsilon=c_r/M+O(\log M/M^2)$, and substituting back,
\[
\varepsilon=\frac{c_r}M+\frac{2c_r^2\log M}{M^2}+O\Big(\frac{\log^2M}{M^3}\Big)+O\Big(\frac1{M^2}\Big).
\]
Since $s_M=1-\varepsilon$, Theorem~\ref{thm:hensley} is proved. \qed

\begin{remark}
At $s=1$ we have $\Phi_M(1)=\sum_{k>M}G_r(I(k))=G_r(a_1>M)$; this is the origin of the interpretation of the leading term given in the introduction.
\end{remark}

\subsection{Proof of Proposition~\ref{prop:cr}}
Let $D(r)=-2\Li(-r)-\log r\,\log(1+r)=1/c_r$. Since $\frac{\d}{\d r}\Li(-r)=-\frac{\log(1+r)}{r}$,
\[
D'(r)=\frac{\log(1+r)}{r}-\frac{\log r}{1+r}.
\]
For $0<r\le1$ both terms are $\ge0$ and the first is positive. For $r>1$, $D'(r)>0$ is equivalent to $(1+r)\log(1+r)>r\log r$, which holds because $x\mapsto x\log x$ is increasing on $[1,\infty)$. Hence $D$ is strictly increasing and $c_r$ strictly decreasing. Since $\Li(-1)=-\pi^2/12$, $D(1)=\pi^2/6$. As $r\to0$, $-2\Li(-r)=2r+O(r^2)$ and $\log r\log(1+r)=r\log r+O(r^2\log(1/r))$, so $D(r)=r(2+\log(1/r))(1+o(1))$. As $r\to\infty$, the inversion formula $\Li(-r)+\Li(-1/r)=-\frac{\pi^2}{6}-\frac12\log^2r$ gives
\[
D(r)=\frac{\pi^2}{3}+2\Li(-1/r)-\log r\,\log\Big(1+\frac1r\Big)\longrightarrow\frac{\pi^2}{3}. \qquad\qed
\]

\section{Proof of Theorem~\ref{thm:good} and Corollary~\ref{cor:good}}\label{sec:good}

Throughout this section $\alpha$ is an integer and $t=2s-1$. For real $x\ge1$ and $s>\frac12$ put
\[
Z_x(s)=\sum_{j=0}^\infty\Big(\frac{r}{(1+(x+j)r)^2}\Big)^s=r^{-s}\sum_{j=0}^\infty\Big(x+j+\frac1r\Big)^{-1-t};
\]
for an integer $x=\alpha$ we have $Z_\alpha(s)=\sum_{k\ge\alpha}g_k(0)^s$, with $g_k$ as in Section~\ref{sec:hensley}.

\emph{The functions $\Theta_r$ and $\tau_r$.} Let $x\ge1$. The numbers $r/(1+(x+j)r)^2$ are at most $r/(1+r)^2\le\frac14$, so $Z_x$ is continuous and strictly decreasing on $(\frac12,\infty)$, and $Z_x(s)\to\infty$ as $s\downarrow\frac12$, because the series diverges for $s=\frac12$. Since $(1+(x+j)r)^2>(1+(x+j-1)r)(1+(x+j)r)$, a telescoping sum gives $Z_x(1)<1/(1+(x-1)r)\le1$. Hence $\Theta_r(x)\in(\frac12,1)$ is well defined, $Z_x(s)>1$ for $\frac12<s<\Theta_r(x)$, and $Z_x(s)<1$ for $s>\Theta_r(x)$. Since $Z_x(s)$ is strictly decreasing in $x$, so is $\Theta_r(x)$. Comparing the series with integrals of the decreasing function $y\mapsto(y+1/r)^{-1-t}$, we obtain
\begin{equation}\label{eq:Zint}
\frac{(x+1/r)^{-t}}{t\,r^{s}}<Z_x(s)<\frac{(x-1+1/r)^{-t}}{t\,r^{s}}\qquad\big(x\ge1,\ s>\tfrac12\big).
\end{equation}
Now let $y>1/\sqrt r$ and $\lambda=\log(y\sqrt r)>0$. The function $\tau\mapsto\log\big(\tau r^{(1+\tau)/2}y^\tau\big)=\log\tau+\frac12\log r+\lambda\tau$ increases strictly from $-\infty$ to $+\infty$ on $(0,\infty)$. Hence $\tau_r(y)$ is well defined, and for every $\tau>0$
\begin{equation}\label{eq:taumono}
\operatorname{sign}\big(\tau\,r^{(1+\tau)/2}y^\tau-1\big)=\operatorname{sign}\big(\tau-\tau_r(y)\big).
\end{equation}
With $v=\lambda\tau$ the equation $\tau r^{(1+\tau)/2}y^\tau=1$ becomes $ve^v=\lambda/\sqrt r$, so that $\tau_r(y)=W(\lambda/\sqrt r)/\lambda$. Since $W'(z)=W(z)/\big(z(1+W(z))\big)$ for $z>0$,
\begin{equation}\label{eq:dtau}
\frac{\d\tau_r}{\d\lambda}=-\frac{W^2}{(1+W)\lambda^2}\in\Big[-\frac{W}{\lambda^2},0\Big),\qquad W=W(\lambda/\sqrt r);
\end{equation}
in particular, $\tau_r$ is strictly decreasing.

\emph{A two-sided estimate.} Let $\alpha\ge1$ and $\delta_\alpha=1/(1+\alpha r)$. If all letters of a word $w=(k_1,\ldots,k_n)$ are at least $\alpha$, then $q_n\ge(1+k_nr)q_{n-1}$ gives $\sigma(w)\le r/(1+\alpha r)$; this also holds for $w=\varnothing$. Since $1+kr+r/(1+\alpha r)=1+(k+\delta_\alpha)r$, Lemma~\ref{lem:ratio} gives, for every such $w$ and every $k\ge\alpha$,
\begin{equation}\label{eq:elltwo}
\frac{r}{(1+(k+\delta_\alpha)r)^2}\le\frac{\ell(wk)}{\ell(w)}\le\frac{r}{(1+kr)^2}.
\end{equation}

\emph{(a)} Let $s=\Theta_r(\alpha)$. By \eqref{eq:elltwo}, $\sum_{k\ge\alpha}\ell(wk)^s\le\ell(w)^sZ_\alpha(s)=\ell(w)^s$ for every word $w$ with letters $\ge\alpha$, and Lemma~\ref{lem:covering} with $\Lambda=\ell$ gives $\dimH F_r(\alpha)\le\Theta_r(\alpha)$.

Next let $\frac12<s<\Theta_r(\alpha+\delta_\alpha)$. Then $Z_{\alpha+\delta_\alpha}(s)>1$, so there is an integer $\beta\ge\alpha$ with
\[
\sum_{k=\alpha}^\beta\Big(\frac{r}{(1+(k+\delta_\alpha)r)^2}\Big)^s\ge1 .
\]
By \eqref{eq:elltwo}, condition \eqref{eq:mdpcond} holds with $\Lambda=\ell$ and $D_n=\{\alpha,\ldots,\beta\}$ for all $n$, and Lemma~\ref{lem:mdp} gives $\dimH F_r(\alpha)\ge\dimH E_{\mathbf D}\ge s$. Hence $\dimH F_r(\alpha)\ge\Theta_r(\alpha+\delta_\alpha)$.

It remains to estimate the difference $\Theta_r(\alpha)-\Theta_r(\alpha+\delta_\alpha)$, which is positive because $\Theta_r$ is strictly decreasing. Write $s_0=\Theta_r(\alpha)$, $s_1=\Theta_r(\alpha+\delta_\alpha)$ and $\eta=\eta_\alpha$, and note that $\delta_\alpha r/(1+\alpha r)=\eta\le r/(1+r)^2\le\frac14$. For $j\ge0$,
\[
\frac{1+(\alpha+j)r}{1+(\alpha+j+\delta_\alpha)r}=\Big(1+\frac{\delta_\alpha r}{1+(\alpha+j)r}\Big)^{-1}\ge(1+\eta)^{-1},
\]
hence $Z_{\alpha+\delta_\alpha}(s)\ge(1+\eta)^{-2s}Z_\alpha(s)\ge(1+\eta)^{-2}Z_\alpha(s)$ for $s\le1$, and therefore $Z_\alpha(s_1)\le(1+\eta)^2$. On the other hand, all the numbers $r/(1+(\alpha+j)r)^2$ are at most $\eta$, so $-Z_\alpha'(s)\ge\log(1/\eta)\,Z_\alpha(s)\ge\log(1/\eta)$ for $\frac12<s\le s_0$. By the mean value theorem,
\[
(s_0-s_1)\log\frac1\eta\le Z_\alpha(s_1)-Z_\alpha(s_0)\le(1+\eta)^2-1\le3\eta .
\]
This proves (a).

\emph{(b)} Let $\alpha\ge2$, $y=\alpha-1+\frac1r$, $t=\tau_r(y)$ and $s=\frac{1+t}2$; note that $y\ge1+\frac1r>\frac1{\sqrt r}$. Since $r^sty^t=1$, \eqref{eq:Zint} with $x=\alpha$ gives $Z_\alpha(s)<1$, that is, $\Theta_r(\alpha)<s$. Moreover $ry=1+(\alpha-1)r>1$, so $t<1$ by \eqref{eq:taumono} with $\tau=1$. By (a), $\dimH F_r(\alpha)\le\Theta_r(\alpha)<\frac{1+t}2<1$.

Similarly, let $x=\alpha+\delta_\alpha$, $y=x+\frac1r$, $t=\tau_r(y)$ and $s=\frac{1+t}2$. Since $r^sty^t=1$, \eqref{eq:Zint} gives $Z_x(s)>1$, that is, $\Theta_r(x)>s$. By (a), and since $\tau_r$ is decreasing and $\delta_\alpha<1$,
\[
\dimH F_r(\alpha)\ge\Theta_r(\alpha+\delta_\alpha)>\frac12+\frac12\,\tau_r\Big(\alpha+\delta_\alpha+\frac1r\Big)\ge\frac12+\frac12\,\tau_r\Big(\alpha+1+\frac1r\Big).
\]

\emph{(c)} Let $y'=\alpha-1+\frac1r$, $y''=\alpha+1+\frac1r$ and $L=\log(\alpha\sqrt r)$. Then $\log(y'\sqrt r)$ and $\log(y''\sqrt r)$ differ from $L$ by $O(1/\alpha)$. For $\lambda$ between these numbers, \eqref{eq:dtau} and the inequality $W(z)\le\log(1+z)$, which follows from $1+ve^v\ge e^v$ for $v\ge0$, give $|\d\tau_r/\d\lambda|=O(\log\log\alpha/\log^2\alpha)$. Hence $\tau_r(y')$ and $\tau_r(y'')$ differ from $\tau_r(\alpha)=W(L/\sqrt r)/L$ by $O\big(\log\log\alpha/(\alpha\log^2\alpha)\big)$, and (b) gives the first formula. The second follows from $W(z)=\log z-\log\log z+o(1)$ as $z\to\infty$ \cite{Corless}, applied with $z=L/\sqrt r$, since $\log z=\log\log\alpha-\frac12\log r+o(1)$, $\log\log z=\log\log\log\alpha+o(1)$ and $L=\log\alpha+O(1)$.

\emph{(d)} For $\alpha\ge1$, (a) gives $\dimH F_r(\alpha)\ge\Theta_r(\alpha+\delta_\alpha)>\frac12$, and $\dimH F_r(0)=\dimH\Omega_r=1$.

Upper bound for $F_r$. If $x\in F_r$ and $\alpha\in\N_0$, there is $N$ with $T_r^Nx\in F_r(\alpha)$, and $x=\chi_w(T_r^Nx)$ with $w=(a_1(x),\ldots,a_N(x))$. Hence $F_r\subset\bigcup_w\chi_w(F_r(\alpha))$, a countable union. Each $\chi_w$ is Lipschitz, so $\dimH F_r\le\dimH F_r(\alpha)$ for every $\alpha$, and (c) gives $\dimH F_r\le\frac12$.

Lower bound for $F_r$. Fix $s\in(0,\frac12)$. Since $(1+kr)(1+(k+2)r)\le(1+(k+1)r)^2$, Lemma~\ref{lem:ratio}(i) gives $\rho_k(\sigma)\ge g_{k+1}(0)$ for all $k\in\N_0$ and $\sigma\in[0,r]$. As $\sum_kg_k(0)^s=\infty$, for every $j\ge1$ there is an integer $\beta_j\ge j$ with $\sum_{k=j}^{\beta_j}g_{k+1}(0)^s\ge1$. Let $n_0=0$ and $n_j=n_{j-1}+1+\lceil j\log(1+\beta_{j+1})\rceil$, and put $D_n=\{j,\ldots,\beta_j\}$ for $n_{j-1}<n\le n_j$. Then \eqref{eq:mdpcond} holds with $\Lambda(w)=|I(w)|$ at every level. If $n_{j-1}<n\le n_j$ with $j\ge2$, then $\log(1+B_n)=\log(1+\beta_j)\le n_{j-1}/(j-1)<n/(j-1)$, so \eqref{eq:Bn} holds. By Lemma~\ref{lem:mdp}, $\dimH E_{\mathbf D}\ge s$. Every point of $E_{\mathbf D}$ has $a_n\ge j$ for $n>n_{j-1}$, so $E_{\mathbf D}\subset F_r$. Letting $s\to\frac12$ gives $\dimH F_r\ge\frac12$. \qed

\begin{proof}[Proof of Corollary~\ref{cor:good}]
Note that $A=(\alpha-1)+\frac1r\ge1+\frac1r>\frac1{\sqrt r}$ and $B>A$, and that $\min\{1,r\}\le r^{(1+\tau)/2}\le\max\{1,r\}$ for $0<\tau\le1$.

(a) Let $\tau=\log\log A/\log A\in(0,1]$. Then $A^\tau=\log A$, so that $\tau A^\tau=\log\log A$, and since $\min\{1,r\}\max\{1,\frac1r\}=1$,
\[
\tau r^{(1+\tau)/2}A^\tau\ge\min\{1,r\}\log\log A\ge1 .
\]
By \eqref{eq:taumono}, $\tau\ge\tau_r(A)$, and Theorem~\ref{thm:good}(b) gives $\dimH F_r(\alpha)<\frac12+\frac12\tau_r(A)\le\frac{1+\tau}2$.

(b) Let $\tau=1/\log B\in(0,1)$. Then $\tau B^\tau=e/\log B$, and therefore
\[
\tau r^{(1+\tau)/2}B^\tau\le\frac{e\max\{1,r\}}{\log B}\le1 .
\]
By \eqref{eq:taumono}, $\tau\le\tau_r(B)$, and Theorem~\ref{thm:good}(b) gives $\dimH F_r(\alpha)>\frac12+\frac12\tau_r(B)\ge\frac{1+\tau}2$.
\end{proof}

\section{Numerical illustrations}\label{sec:num}

By Lemma~\ref{lem:bowen} and \eqref{eq:iterate}, $\dimH E_r(M)$ is the value of $s$ at which the spectral radius of $\cL_{s,M}$ equals $1$. We computed it by collocation of $\cL_{s,M}$ at $40$ to $80$ Chebyshev points of $[0,1]$, combined with a root finder in $s$. For $r=1$ the method reproduces the known values $\dimH E_1(1)=0.5312805062\ldots$ and $\dimH E_1(2)=0.7056609080\ldots$ \cite{JP}. For $r\ge2$ we checked the values against the same computation for the two-step operator $\cL_{s,M}^2$, whose branches are uniformly contracting. Increasing the number of nodes changes the values in Tables~\ref{tab:dims}--\ref{tab:hensley} by less than $10^{-9}$. These computations are not rigorous.

\begin{table}[H]
\centering
\caption{Values of $\dimH E_r(M)$.}\label{tab:dims}
\begin{tabular}{cccccc}
\toprule
$M$ & $r=0.1$ & $r=0.5$ & $r=1$ & $r=2$ & $r=10$\\
\midrule
1 & 0.270935 & 0.444155 & 0.531281 & 0.609101 & 0.721837 \\
2 & 0.417170 & 0.625074 & 0.705661 & 0.765932 & 0.837163 \\
5 & 0.632710 & 0.818891 & 0.867619 & 0.898024 & 0.928650 \\
10 & 0.774465 & 0.906342 & 0.933235 & 0.948829 & 0.963728 \\
20 & 0.875241 & 0.953599 & 0.967175 & 0.974794 & 0.981922 \\
50 & 0.948449 & 0.981976 & 0.987236 & 0.990151 & 0.992860 \\
100 & 0.974449 & 0.991166 & 0.993726 & 0.995143 & 0.996461 \\
\bottomrule
\end{tabular}
\end{table}

\begin{table}[H]
\centering
\caption{The bounds of Theorem~\ref{thm:jarnik} (with $\max\{0,s_-\}$) and $\dimH E_r(M)$.}\label{tab:bounds}
\begin{tabular}{ccccccc}
\toprule
 & \multicolumn{3}{c}{$r=0.1$} & \multicolumn{3}{c}{$r=1$}\\
\cmidrule(lr){2-4}\cmidrule(lr){5-7}
$M$ & $s_-$ & $\dimH$ & $s_+$ & $s_-$ & $\dimH$ & $s_+$\\
\midrule
1 & 0.2194 & 0.2709 & 0.3265 & 0.0000 & 0.5313 & 0.8050 \\
2 & 0.3576 & 0.4172 & 0.4803 & 0.2630 & 0.7057 & 0.8938 \\
5 & 0.5657 & 0.6327 & 0.6972 & 0.5850 & 0.8676 & 0.9602 \\
10 & 0.7109 & 0.7745 & 0.8291 & 0.7590 & 0.9332 & 0.9825 \\
20 & 0.8243 & 0.8752 & 0.9147 & 0.8688 & 0.9672 & 0.9925 \\
50 & 0.9185 & 0.9484 & 0.9697 & 0.9445 & 0.9872 & 0.9975 \\
100 & 0.9569 & 0.9744 & 0.9867 & 0.9717 & 0.9937 & 0.9989 \\
\bottomrule
\end{tabular}
\end{table}

Table~\ref{tab:hensley} compares $\dimH E_r(M)$ with the one-term and two-term approximations of Theorem~\ref{thm:hensley}. The last column is $M^2$ times the difference between the two-term approximation and the dimension; in accordance with Theorem~\ref{thm:hensley} it stays bounded. The constants are $c_{0.5}=0.848986$, $c_1=0.607927$ and $c_2=0.473486$.

\begin{table}[H]
\centering
\caption{Theorem~\ref{thm:hensley}: $H_1=1-c_r/M$, $H_2=H_1-2c_r^2\log M/M^2$.}\label{tab:hensley}
\begin{tabular}{cccccc}
\toprule
$r$ & $M$ & $\dimH E_r(M)$ & $H_1$ & $H_2$ & $M^2(H_2-\dimH)$\\
\midrule
$0.5$ & 25 & 0.96312420 & 0.96604055 & 0.95861625 & $-2.817$ \\
 & 50 & 0.98197637 & 0.98302028 & 0.98076452 & $-3.030$ \\
 & 100 & 0.99116590 & 0.99151014 & 0.99084628 & $-3.196$ \\
 & 200 & 0.99564720 & 0.99575507 & 0.99556412 & $-3.323$ \\
 & 400 & 0.99784490 & 0.99787753 & 0.99782355 & $-3.416$ \\
\midrule
$1$ & 25 & 0.97392487 & 0.97568292 & 0.97187614 & $-1.280$ \\
 & 50 & 0.98723648 & 0.98784146 & 0.98668483 & $-1.379$ \\
 & 100 & 0.99372581 & 0.99392073 & 0.99358034 & $-1.455$ \\
 & 200 & 0.99690023 & 0.99696036 & 0.99686246 & $-1.511$ \\
 & 400 & 0.99846220 & 0.99848018 & 0.99845250 & $-1.551$ \\
\midrule
$2$ & 25 & 0.97995449 & 0.98106054 & 0.97875130 & $-0.752$ \\
 & 50 & 0.99015135 & 0.99053027 & 0.98982864 & $-0.807$ \\
 & 100 & 0.99514340 & 0.99526514 & 0.99505865 & $-0.848$ \\
 & 200 & 0.99759510 & 0.99763257 & 0.99757318 & $-0.877$ \\
 & 400 & 0.99880511 & 0.99881628 & 0.99879949 & $-0.898$ \\
\bottomrule
\end{tabular}
\end{table}

Figure~\ref{fig:dim} shows $\dimH E_r(M)$ as a function of $\log_{10}r$ for $M=1,2,5$, together with the small-$r$ approximation $\log(M+1)/\log(1/r)$ of Corollary~\ref{cor:jarnik}(b) for $M=1$.

\begin{figure}[H]
\centering
\begin{tikzpicture}
\begin{axis}[width=0.8\textwidth,height=7cm,xlabel={$\log_{10}r$},ylabel={$\dimH E_r(M)$},xmin=-2,xmax=1,ymin=0,ymax=1,grid=major,legend pos=south east,legend style={font=\small},tick label style={font=\small}]
\addplot[thick,blue] coordinates {(-2.000,0.14956) (-1.875,0.15911) (-1.750,0.16984) (-1.625,0.18193) (-1.500,0.19561) (-1.375,0.21109) (-1.250,0.22864) (-1.125,0.24851) (-1.000,0.27093) (-0.875,0.29608) (-0.750,0.32403) (-0.625,0.35469) (-0.500,0.38779) (-0.375,0.42281) (-0.250,0.45903) (-0.125,0.49551) (0.000,0.53128) (0.125,0.56538) (0.250,0.59702) (0.375,0.62567) (0.500,0.65105) (0.625,0.67314) (0.750,0.69211) (0.875,0.70823) (1.000,0.72184)};
\addlegendentry{$M=1$}
\addplot[thick,red] coordinates {(-2.000,0.23655) (-1.875,0.25145) (-1.750,0.26809) (-1.625,0.28671) (-1.500,0.30755) (-1.375,0.33085) (-1.250,0.35682) (-1.125,0.38559) (-1.000,0.41717) (-0.875,0.45139) (-0.750,0.48785) (-0.625,0.52589) (-0.500,0.56462) (-0.375,0.60299) (-0.250,0.63990) (-0.125,0.67437) (0.000,0.70566) (0.125,0.73332) (0.250,0.75723) (0.375,0.77751) (0.500,0.79446) (0.625,0.80850) (0.750,0.82002) (0.875,0.82946) (1.000,0.83716)};
\addlegendentry{$M=2$}
\addplot[thick,green!50!black] coordinates {(-2.000,0.38344) (-1.875,0.40661) (-1.750,0.43208) (-1.625,0.45998) (-1.500,0.49038) (-1.375,0.52321) (-1.250,0.55822) (-1.125,0.59495) (-1.000,0.63271) (-0.875,0.67059) (-0.750,0.70756) (-0.625,0.74260) (-0.500,0.77483) (-0.375,0.80362) (-0.250,0.82865) (-0.125,0.84991) (0.000,0.86762) (0.125,0.88214) (0.250,0.89391) (0.375,0.90337) (0.500,0.91093) (0.625,0.91697) (0.750,0.92177) (0.875,0.92560) (1.000,0.92865)};
\addlegendentry{$M=5$}
\addplot[dashed,blue,domain=-2:-0.6,samples=40] {ln(2)/(-x*ln(10))};
\addlegendentry{$\log2/\log(1/r)$}
\end{axis}
\end{tikzpicture}
\caption{$\dimH E_r(M)$ for $M=1,2,5$ and $10^{-2}\le r\le10$.}\label{fig:dim}
\end{figure}

For the sets $F_r(\alpha)$ the alphabet is infinite. For $\alpha\ge1$ the maps $u_k$, $k\ge\alpha$, form an infinite conformal iterated function system with limit set $F_r(\alpha)$, and by the results of \cite{MU96}, $\dimH F_r(\alpha)$ is the value of $s$ at which the spectral radius of the operator $f\mapsto\sum_{k\ge\alpha}g_k^s\,(f\circ u_k)$ equals $1$. We computed it by the same collocation method, treating the digits $\alpha\le k\le\alpha+3000$ explicitly and the remaining ones through the Taylor expansion of $f$ at $0$ up to order $4$; this leads to the sums $\sum_{k>k_0}g_k(t)^s\,u_k(t)^j=r^{-s-j}\zeta\big(2s+j,k_0+1+(1+rt)/r\big)$. Using $50$ instead of $40$ nodes and doubling the number of explicit digits changes the values by less than $10^{-14}$. For $r=1$ and $\alpha=1$, that is, for the irrationals whose partial quotients are all at least $2$, we obtain $0.8408845864$. The numbers $\Theta_r(x)$ were computed from the equation $r^{-s}\zeta(2s,x+1/r)=1$.

Table~\ref{tab:good} shows that all computed dimensions lie in the intervals of Theorem~\ref{thm:good}(a). The lengths $d_2$ of these intervals are well below the bound $3\eta_\alpha/\log(1/\eta_\alpha)$ of part (a), and $\dimH F_r(\alpha)$ is closer to the right end $\Theta_r(\alpha)$ of the interval than to its left end. The approximation $\frac12+W(L/\sqrt r)/(2L)$ of Theorem~\ref{thm:good}(c) equals $0.638994$ for $r=1$, $\alpha=100$, and $0.609757$ for $r=1$, $\alpha=1000$.

\begin{table}[H]
\centering
\caption{Theorem~\ref{thm:good}: the bounds $b_-=\frac12+\frac12\tau_r(\alpha+1+\frac1r)$ and $b_+=\frac12+\frac12\tau_r(\alpha-1+\frac1r)$ of part (b), rounded down and up, $\dimH F_r(\alpha)$, and the differences $d_1=\Theta_r(\alpha)-\dimH F_r(\alpha)$ and $d_2=\Theta_r(\alpha)-\Theta_r\big(\alpha+\frac1{1+\alpha r}\big)$ of part (a).}\label{tab:good}
\begin{tabular}{ccccccc}
\toprule
$r$ & $\alpha$ & $b_-$ & $\dimH F_r(\alpha)$ & $b_+$ & $d_1$ & $d_2$\\
\midrule
$0.5$ & 2 & 0.81728 & 0.85491101 & 0.89208 & $9.1\cdot10^{-3}$ & $2.0\cdot10^{-2}$ \\
 & 5 & 0.77378 & 0.78940310 & 0.79845 & $1.5\cdot10^{-3}$ & $3.8\cdot10^{-3}$ \\
 & 20 & 0.71415 & 0.71695424 & 0.71804 & $5.6\cdot10^{-5}$ & $1.8\cdot10^{-4}$ \\
 & 100 & 0.66775 & 0.66809025 & 0.66821 & $1.1\cdot10^{-6}$ & $4.5\cdot10^{-6}$ \\
 & 1000 & 0.62937 & 0.62939288 & 0.62940 & $5.1\cdot10^{-9}$ & $2.5\cdot10^{-8}$ \\
\midrule
$1$ & 2 & 0.75000 & 0.78595347 & 0.82060 & $5.4\cdot10^{-3}$ & $1.3\cdot10^{-2}$ \\
 & 5 & 0.71584 & 0.72830713 & 0.73482 & $5.9\cdot10^{-4}$ & $1.7\cdot10^{-3}$ \\
 & 20 & 0.67231 & 0.67435513 & 0.67512 & $1.8\cdot10^{-5}$ & $6.9\cdot10^{-5}$ \\
 & 100 & 0.63865 & 0.63890881 & 0.63900 & $3.6\cdot10^{-7}$ & $1.7\cdot10^{-6}$ \\
 & 1000 & 0.60973 & 0.60975179 & 0.60976 & $1.7\cdot10^{-9}$ & $9.6\cdot10^{-9}$ \\
\midrule
$2$ & 2 & 0.69157 & 0.71938587 & 0.74470 & $2.2\cdot10^{-3}$ & $6.0\cdot10^{-3}$ \\
 & 5 & 0.66787 & 0.67667170 & 0.68096 & $1.9\cdot10^{-4}$ & $6.6\cdot10^{-4}$ \\
 & 20 & 0.63788 & 0.63930904 & 0.63983 & $5.5\cdot10^{-6}$ & $2.4\cdot10^{-5}$ \\
 & 100 & 0.61397 & 0.61415186 & 0.61422 & $1.1\cdot10^{-7}$ & $6.1\cdot10^{-7}$ \\
 & 1000 & 0.59244 & 0.59245162 & 0.59246 & $5.7\cdot10^{-10}$ & $3.6\cdot10^{-9}$ \\
\bottomrule
\end{tabular}
\end{table}

\section{Concluding remarks}\label{sec:concl}

\textbf{Large $r$.} For fixed $M$ the numerical values suggest that $\dimH E_r(M)$ increases with $r$; for instance, $\dimH E_r(1)$ equals $0.531281$, $0.721837$ and approximately $0.7756$ for $r=1$, $10$ and $100$. As $r\to\infty$ the two-step branches $u_0\circ u_0$ and $u_0\circ u_k$, $k\ge1$, converge to the maps $t\mapsto t/(1+t)$ and $t\mapsto(k+t)/(k+1+t)$, the first of which has a parabolic fixed point at $0$, while the branches $u_k\circ u_j$ with $k\ge1$ shrink to points. It is an open problem to determine $\lim_{r\to\infty}\dimH E_r(M)$, for instance in terms of an induced version of this parabolic system. Our bound $s_-(r,M)$ is useless in this regime (Remark~\ref{rem:jarnik}).

\textbf{Joint limits.} Corollary~\ref{cor:jarnik}(b) and Theorem~\ref{thm:hensley} describe the regimes $r\to0$ with $M$ fixed, and $M\to\infty$ with $r$ fixed, and Corollary~\ref{cor:jarnik}(c) shows that the transition between them takes place when $Mr$ is of order one. Corollary~\ref{cor:jarnik}(c) gives only the first-order behavior of $1-\dimH E_r(M)$, and only when $\log(1+Mr)=o(\log(1/r))$; if $Mr$ grows like a power of $1/r$, the bounds of Theorem~\ref{thm:jarnik} still give the order of magnitude of $1-\dimH E_r(M)$, but not its asymptotics. It would be interesting to find the second-order behavior in the joint limit, and the asymptotics when $Mr$ grows like a power of $1/r$.

\textbf{Large digits.} Theorem~\ref{thm:good}(a) determines $\dimH F_r(\alpha)$ up to $O(\alpha^{-2}/\log\alpha)$, and in Table~\ref{tab:good} the difference $\Theta_r(\alpha)-\dimH F_r(\alpha)$ is less than half the length of the interval in (a). For $r=1$ the expansion of \cite[Theorem~1.2]{DFSU23} describes $\dimH F_1(\alpha)$ to any order in $1/\alpha$. It would be interesting to obtain such an expansion for every $r>0$, for instance by applying the general perturbation theory of \cite{DFSU23} to the systems $\{u_k:k\ge\alpha\}$.

\textbf{Other digit sets.} The method of Section~\ref{sec:jarnik} applies to $E_D$ for every finite $D\subset\N_0$. For instance, it gives $\dimH E_D\,\log(1/r)\to\log|D|$ as $r\to0$ whenever $D$ is fixed with $|D|\ge2$. The set $E_r(1)$ of numbers with digits in $\{0,1\}$ plays the role of the classical set $E_2$ of numbers with partial quotients in $\{1,2\}$, whose dimension is known rigorously to a hundred decimal digits \cite{JP}.

\textbf{Exceptional sets with prescribed growth.} The sets of numbers for which the largest digit, or the sum of the digits, grows at a prescribed rate are treated in the companion paper \cite{T3}; Theorem~\ref{thm:jarnik} and Corollary~\ref{cor:jarnik}(a) are the starting point there.

\section*{Statements and Declarations}

\noindent\textbf{Funding.} No funding was received for conducting this study.

\smallskip
\noindent\textbf{Competing Interests.} The authors have no competing interests to declare that are relevant to the content of this article.

\smallskip
\noindent\textbf{Data Availability.} No datasets were used. The values $s_\pm$ in Table~\ref{tab:bounds} and the bounds in Table~\ref{tab:good} follow from the formulas of the paper; the dimensions in Tables~\ref{tab:dims}--\ref{tab:good} and Figure~\ref{fig:dim} were computed with the collocation methods described in Section~\ref{sec:num}, and the code is available from the corresponding author upon reasonable request.

\end{document}